\documentclass{article}
\usepackage{amsthm}
\usepackage{amsfonts}
\usepackage{amsmath}
\usepackage{latexsym}
\usepackage{mathtools}
\theoremstyle{definition}
\newtheorem{thm}{Theorem}
\newtheorem{thma}{Theorem}

\newtheorem{thm*}{Theorem}
\newtheorem{prop}{Proposition}
\newtheorem{lem}{Lemma}
\newtheorem{dfn}{Definition}

\theoremstyle{remark}

\newtheorem*{rem*}{Remark}

\usepackage{xcolor}

\title{Convergence to pulled fronts and the behavior of level sets in monostable reaction-diffusion equations}
\author{Ryo Kiyono}
\date{}

\begin{document}
\maketitle

\begin{abstract}
We study the large-time behavior of solutions of the monostable reaction-diffusion equation $u_t=\Delta_x u +u_{yy} +f(u)$ ($x \in \mathbb{R}^{n-1}$, $y \in \mathbb{R}$, $t>0$), with the unstable equilibrium $0$ and the stable equilibrium $1$. In particular,  we consider the initial data that is asymptotic to $\Phi_c(y-v_0(x))$ as $y\rightarrow\infty$ uniformly in $x$, where $\Phi_c$ is {a} traveling front {solution} joining 1 and 0 with speed $c$ {and $v_0(x)$ is a given bounded continuous function}. {It is shown} that the level sets of solutions are approximated by a solution $V$ of the equation
$V_t=\Delta_x V-\lambda_+(c)|\nabla_x V|^2+c$,
where $\lambda_+(c)$ denotes the larger root of the quadratic equation $\lambda^2+c\lambda+f^{\prime}(0)=0$. 

\end{abstract}

\section{Introduction}
 In this paper, we consider the following monostable reaction-diffusion equation:
\begin{equation}\label{Rea-Diff}
\left\{
\begin{aligned}
&u_{t}=\Delta u+f(u),\, && x\in\mathbf{R}^{n-1},\,y\in\mathbf{R},\, t>0,\\
&u(x,y,0)=u_{0}(x,y),\, && x\in\mathbf{R}^{n-1},\, y\in\mathbf{R}.
\end{aligned}
\right.
\end{equation}
Here $\Delta=\Delta_x+\partial^2_y=\partial^2_{x_1}+\cdots +\partial^2_{x_{n-1}}+\partial^2_{y}$ and $n\ge2$. Throughout the paper, the initial data $u_0$ is assumed to be nonnegative, bounded and uniformly continuous, and the reaction term $f$ is assumed to be of class $C^1$ and to satisfy the following condition.
\begin{equation*}
\mbox{(F)} \
\left\{
\begin{aligned}
&f(0)=f(1)=0,\quad f^{\prime}(0)>0,\quad f^{\prime}(1)<0,
\\
&f(s)>0 \ (s\in(0,1)),\quad f(s)<0\ (s\in(-\infty,0)\cup(1,\infty)).
\end{aligned}
\right.
\end{equation*}
Under condition (F), it is well-known that there exists a minimal speed $c^{*}\ge2\sqrt{f^{\prime}(0)}$ such that {one-dimensional} traveling front solutions joining the equilibria 1 and 0 exist for every {speed} $c\ge c^*$. More precisely, for any $c\ge c^{*}$, equation \eqref{Rea-Diff} has a solution written in the form $u(x,y,t)=\Phi_c(y-ct)$ for a profile function $\Phi_{c}$ satisfying
\begin{gather}
\Phi_{c}^{\prime\prime}+c \Phi_{c}^{\prime}+f(\Phi_c)=0,\\
\Phi_{c}(-\infty)=1,\, \Phi_{c}(+\infty)=0.
\end{gather}
It is known (see, for example, \cite{MR509494}) that $\Phi_c$ satisfies
\begin{equation}\label{frac}
\lim_{z\rightarrow\infty}\frac{\Phi_c^{\prime}(z)}{\Phi_c(z)}=\left\{
\begin{aligned}
\lambda_+(c) \quad \mbox{if} \quad c>c^{*},\\
\lambda_-(c) \quad \mbox{if} \quad c=c^{*},
\end{aligned}
\right.
\end{equation}
where $\lambda_{+}(c)$ and $\lambda_{-}(c)$ are the larger root and the smaller root of the quadratic equation
\begin{equation}
\lambda^{2}+c\lambda+f^{\prime}(0)=0,
\end{equation}
respectively. {We note that both roots are negative, and that \eqref{frac} implies
\begin{equation}\label{asym} 
\Phi_{c}(z)=\left\{
\begin{aligned}
e^{\lambda_+(c)z+o(z)} && \mbox{if} \quad c>c^{*}, \\ 
e^{\lambda_-(c)z+o(z)} && \mbox{if} \quad c=c^{*} 
\end{aligned}
\right.
\qquad\mbox{ as } z\to\infty.
\end{equation}
}
The traveling front solution $u(x,y,t)=\Phi_c(y-ct)$ is called a pulled front if $c=c^{*}=2\sqrt{f^{\prime}(0)}$ or $c>c^{*}$,  and is called a pushed front if $c=c^{*}>2\sqrt{f^{\prime}(0)}$.

It is also well-known that $\Phi_c$ is asymptotically stable in the one-dimensional case: if the variable $x$ is absent from \eqref{Rea-Diff} and the initial data satisfies 
\begin{equation*}
\lim_{y\to\infty}\frac{u_0(y)}{\Phi_c(y-y_0)}=1,\qquad \liminf_{y\to-\infty}u_0(y)>0,
\end{equation*}
then the solution $u(y,t)$ converges to $\Phi_c(y-ct-y_0)$ {uniformly for $y$} \mbox{as $t\to\infty$}. For further details and related results {in the one-dimensional case}, see \cite{MR705746, MR494541,MR4412555,MR422875,KPP,MR803086,MR639447, MR682241,MR509494}.
Similar asymptotic behavior {is observed} in higher dimensional cases. In \cite{MyPaper,MR3746497}, it was shown that the solution $u(x,y,t)$ behaves like $\Phi_c(y-\gamma(x,t))$ for some function $\gamma(x,t)$ as $t\to\infty$, provided that the initial data $u_0(x,y)$ behaves like $\Phi_c(y-v_0(x))$ for some $v_0(x)$ as $y\to\infty$ and remains uniformly positive as $y\rightarrow-\infty$ (see Theorems B and C below). Therefore, the function $\gamma(x,t)$ determines the asymptotic behavior of the solution $u(x,y,t)$. Our concern is to identify an equation which governs the behavior of $\gamma(x,t)$.

For bistable reaction-diffusion equations, this problem was solved by Matano and Nara \cite{MR2837694}.
Under some mild assumptions on initial data,
they showed that {a} solution converges to $\Psi(y-\gamma(x,t))$ for some function $\gamma(x,t)$, where $\Psi$ denotes a one-dimensional traveling {front} solution joining stable equilibria, and that $\gamma(x,t)$ is approximated by mean curvature flow with a drift term. More precisely, they established the following results.

\begin{thma}[\cite{MR2837694}] \label{thma}
Suppose that $f$ satisfies
\begin{gather*}
f(0)=f(1)=0,\quad f^{\prime}(0)<0,\quad f^{\prime}(1)<0, \quad
f(s) \left\{ 
\begin{aligned}
&>0 &&\mbox{if } s \in (-\infty,0), \\
&<0 &&\mbox{if } s \in (1,\infty)
\end{aligned}
\right.
\end{gather*}
and that there exist $c\in\mathbf{R}$ and $\Psi \in C^2 (\mathbf{R})$ satisfying
\begin{gather*}
\Psi^{\prime\prime}+c\Psi^{\prime}+f(\Psi)=0, \quad
\lim_{z\to-\infty}\Psi(z)=1, \quad \lim_{z\to\infty}\Psi(z)=0.
\end{gather*}
Put 
\begin{gather*}
s_+:=\inf \{ s_0 \in (0,1); \, f>0 \mbox{ on } (s_0,1)\},\\
s_-:=\sup \{ s_0 \in (0,1); \, f<0 \mbox{ on } (0,s_0)\},
\end{gather*}
and suppose that $u_0$ satisfies
\begin{equation}
\liminf_{y\rightarrow-\infty}\inf_{x\in\mathbf{R}^{n-1}}u_0 (x,y)>s_+,\quad \limsup_{y\rightarrow\infty}\sup_{x\in\mathbf{R}^{n-1}}u_0 (x,y)<s_-.
\end{equation}
Let $u$ be a solution of \eqref{Rea-Diff}.
Then there exists a smooth function  $\gamma=\gamma(x,t)$ with the following properties.
\begin{enumerate}
\item[(i)] 
There exists $T>0$ such that 
\begin{equation*}
\{ (x,y,t) \in \mathbf{R}^{n-1} \times \mathbf{R} \times [T,\infty); \, u(x,y,t)=\Psi(0)\}=\{y=\gamma(x,t)\}.
\end{equation*}
Moreover, it holds that
\begin{equation*}
\lim_{t\rightarrow\infty}\sup_{(x,y)\in\mathbf{R}^n }|u(x,y,t)-\Psi(y-\gamma(x,t))|=0.
\end{equation*}
\item[(ii)]
For any $\varepsilon>0$, there exists $\tau_{\varepsilon}\in[T,\infty)$ such that the solution $U(x,t)$ of the problem
\begin{equation*}
\left\{
\begin{aligned}
&\frac{U_t}{\sqrt{1+|\nabla_x U|^2}}=\mathrm{div}\left(\frac{\nabla_x U}{\sqrt{1+|\nabla_x U|^2}}\right)+c,&&x\in\mathbf{R}^{n-1},t>0,\\
&U(x,0)=\gamma(x,\tau_{\varepsilon}),&&x\in\mathbf{R}^{n-1},
\end{aligned}
\right.
\end{equation*}
satisfies
\begin{equation*}
\sup_{x\in\mathbf{R}^{n-1},t\ge\tau_{\varepsilon}}|\gamma(x,t)-U(x,t-\tau_{\varepsilon})|\le\varepsilon.
\end{equation*}
\end{enumerate}
\end{thma}

Recently, it was shown in \cite{MyPaper} that assertions analogous to those in Theorem~A hold also for monostable equations, provided that $\Phi_{c}$ is a pushed front.

\begin{thma}[\cite{MyPaper}] \label{thmc}
Assume (F), let $u$ be a solution of \eqref{Rea-Diff} and suppose that
\begin{equation}
\label{init1}
\liminf_{y\to-\infty}\inf_{x\in\mathbf{R}^{n-1}}u_{0}(x,y)>0{,} \\
\end{equation}

\begin{equation}
\label{init3}
\begin{gathered}
c=c^*>2\sqrt{f'(0)}, \\
\limsup_{y\to\infty}\sup_{x\in\mathbf{R}^{n-1}} u_{0}(x,y)e^{-\lambda_1 y}<\infty \ \mbox{ for some } \ \lambda_1<\lambda_+(c){.}
\end{gathered}
\end{equation}
Then there exists a smooth function  $\gamma=\gamma(x,t)$ with the following properties.
\begin{enumerate}
\item[(i)] 
There exists $T>0$ such that 
\begin{equation*}
\{ (x,y,t) \in \mathbf{R}^{n-1} \times \mathbf{R} \times [T,\infty); \, u(x,y,t)=\Phi_{c^*}(0)\}=\{y=\gamma(x,t)\}.
\end{equation*}
Moreover, it holds that
\begin{equation*}
\lim_{t\rightarrow\infty}\sup_{(x,y)\in\mathbf{R}^n }|u(x,y,t)-\Phi_{c^*}(y-\gamma(x,t))|=0.
\end{equation*}
\item[(ii)]
For any $\varepsilon>0$, there exists $\tau_{\varepsilon}\in[T,\infty)$ such that the solution $U(x,t)$ of the problem
\begin{equation}\label{MCF}
\left\{
\begin{aligned}
&\frac{U_t}{\sqrt{1+|\nabla_x U|^2}}=\mathrm{div}\left(\frac{\nabla_x U}{\sqrt{1+|\nabla_x U|^2}}\right)+c^*,&&x\in\mathbf{R}^{n-1},t>0,\\
&U(x,0)=\gamma(x,\tau_{\varepsilon}),&&x\in\mathbf{R}^{n-1},
\end{aligned}
\right.
\end{equation}
satisfies
\begin{equation*}
\sup_{x\in\mathbf{R}^{n-1},t\ge\tau_{\varepsilon}}|\gamma(x,t)-U(x,t-\tau_{\varepsilon})|\le\varepsilon.
\end{equation*}
\end{enumerate}
\end{thma}

\begin{rem*}
\leavevmode
\begin{enumerate}
\item It was also shown in \cite{MyPaper} that assertion (i) still holds if \eqref{init3} is replaced by 
\begin{equation}
  \thinmuskip=2mu
  \thickmuskip=3mu
  0 < \liminf_{y\to\infty}
      \mkern-5mu \inf_{x\in\mathbf{R}^{n-1}}\mkern-9mu
      \frac{u_0(x,y)}{\Phi_c(y)},\;
      \limsup_{y\to\infty}
      \mkern-5mu \sup_{x\in\mathbf{R}^{n-1}}\mkern-9mu
      \frac{u_0(x,y)}{\Phi_c(y)} < \infty
      \enspace \text{for some } c \ge c^* \label{init2}
\end{equation}
and $\Phi_{c^*}$ is replaced with $\Phi_c$.

\item As is well-known in the one-dimensional case, the front of a solution of \eqref{Rea-Diff} propagates with the minimal speed if an initial datum decays fast enough. The decay condition in \eqref{init3}, together with \eqref{init1}, guarantees convergence to a traveling front solution with the minimal speed.
\end{enumerate}
\end{rem*}

In the case where $\Phi_c$ is not necessarily a pushed front, Wang \cite{MR3746497} obtained the following result.

\begin{thma}[\cite{MR3746497}] \label{thmb}
In addition to (F), assume that 
\begin{equation}\label{assmpf}
0<f'(0)u-f(u)<Mu^{1+\alpha}
\quad \mbox{if } \ u \in (0,1)
\end{equation}
for some constants $M>0$ and $\alpha \in (0,1]$.
Then, there exists $\delta_0>0$ such that if the initial data $u_0$ satisfies {\eqref{init2} and} 
\begin{equation}
\liminf_{y \to -\infty} \inf_{x \in \mathbb{R}^{n-1}} u_0(x,y)>1-\delta_0, \label{lbidni} 
\end{equation}
the following are true.
\begin{enumerate}
\item[(i)]
The assertion of Theorem~{B} (i) with {$\Phi_{c^*}$} replaced by $\Phi_c$ holds for some smooth function $\gamma=\gamma(x,t)$.
\item[(ii)]
For any $\varepsilon>0$, there exists $T_{\varepsilon}>0$ such that the inequalities
\begin{equation*}
v^-(x,t{-T_{\varepsilon}})-\varepsilon\le\gamma(x,t)\le v^+(x,t{-T_{\varepsilon}})+\varepsilon,\quad t\ge T_{\varepsilon},
\end{equation*}
hold for the solutions $v^-$ and $v^+$ of the initial value problems
\begin{equation*}
\left\{
\begin{aligned}
v^-_t&=\Delta_x v^--k|\nabla_x v^-|^2+c, && x\in\mathbf{R}^{n-1}, \, t>0,\\
v^-(x,0)&=\gamma(x,T_{\varepsilon}),         && x\in\mathbf{R}^{n-1},
\end{aligned}
\right.
\end{equation*}
\begin{equation*}
\left\{
\begin{aligned}
v^+_t&=\Delta_x v^++k|\nabla_x v^+|^2+c, && x\in\mathbf{R}^{n-1}, \, t>0,\\
v^+(x,0)&=\gamma(x,T_{\varepsilon}),         && x\in\mathbf{R}^{n-1},
\end{aligned}
\right.
\end{equation*}
where $k:=\sup_{z\in\mathbf{R}}|\Phi^{\prime\prime}_c(z)|/|\Phi^{\prime}_c(z)|$.
\end{enumerate}
\end{thma}


The aim of this paper is to obtain a more precise description of the asymptotic behavior of $\gamma(x,t)$ in the case where $\Phi_c$ is a pulled front. Theorem C (ii) only provides upper and lower bounds of $\gamma(x,t)$, {whereas} our main {result reveals} the convergence of $\gamma(x,t)$ to a function $V(x,t)$ {which is} different from mean curvature flow. The precise statement is given as follows.

\begin{thm}\label{Main2}
Suppose that (F) holds, and that $u_0$ satisfies \eqref{init1} and 
\begin{equation}\label{init_asym}
\lim_{y\rightarrow\infty}\frac{u_0(x,y)}{\Phi_c(y-v_0(x))}=1\mbox{ uniformly in }x,
\end{equation}
for some $c\ge c^*$ and $v_0\in\mathrm{BC}(\mathbf{R}^{n-1})$. Then, the following hold.
\begin{enumerate}
\item[(i)] If $c>c^*$, then $\gamma(x,t)$ satisfies 
\begin{equation*}
\lim_{t\rightarrow\infty}\sup_{x\in\mathbf{R}^{n-1}}|\gamma(x,t)-V(x,t)|=0,
\end{equation*}
where $V$ is the solution of the initial value problem
\begin{equation}\label{eq5}
\left\{
\begin{aligned}
&V_t=\Delta_x V-\lambda_+(c)|\nabla_xV|^2+c, && x\in\mathbf{R}^{n-1},t>0,\\
&V(x,0)=v_0(x),&&x\in\mathbf{R}^{n-1}.
\end{aligned}
\right.
\end{equation}
\end{enumerate}
\item[(ii)] The same assertion {as} in (i) holds for $c=c^*$ if the following are satisfied.
\begin{gather}
\label{Ccon}
c^*=2\sqrt{f^{\prime}(0)},\qquad
\lim_{z\rightarrow\infty}{\frac{e^{\lambda_+(c^*)z}}{\Phi_{c^*}(z)}}=0,\\
\label{CRea}
f^{\prime}(u)\le f^{\prime}(0)\quad(u\in[0,\delta_0]) \quad \mbox{for some} \quad \delta_0\in(0,1).
\end{gather}
\end{thm}
The equation \eqref{eq5} can be {formally derived} as follows. First, substituting $\Phi_c(y-V(x,t))$ into \eqref{Rea-Diff}, we have
\begin{equation*}
 -V_t \Phi_c^{\prime} =-\Delta_x V \Phi_c^{\prime} +|\nabla_x V|^2 \Phi_c^{\prime\prime}-c\Phi_c^{\prime}.
\end{equation*} 
Dividing both sides by $-\Phi_c^{\prime}$, we obtain
\begin{equation*}
V_t=\Delta_x V-\frac{\Phi_c^{\prime\prime}}{\Phi_c^{\prime}}|\nabla_x V|^2+c.
\end{equation*}
Finally, formally letting $y\rightarrow\infty$, we have
\begin{equation*}
V_t=\Delta_x V-\lambda_+(c)|\nabla_x V|^2+c.
\end{equation*}
The resulting equation is precisely \eqref{eq5}. {We take the limit $y\rightarrow\infty$ because} the leading edge {would} govern the asymptotic motion of the level sets. 

 We prove Theorem~1 by constructing comparison functions {of} the form
\begin{equation*}
w^{\pm}(x,y,t)=\Phi_c(y-ct-V_{\delta}^{\mp}(x,t))\pm Me^{\lambda(y-ct)},
\end{equation*}
where $\lambda$ is a suitably chosen {number}, $V_{\delta}^{\pm}$ is the solution of
\begin{equation*}
(V_{\delta}^{\pm})_t=\Delta_x V_{\delta}^{\pm}-(\lambda_+(c)\pm \delta)|\nabla_x V_{\delta}^{\pm}|^2,
\end{equation*}
and $M>0$ is {an} arbitrary {number}.
We prove that $w^{+}$ and $w^-$ are a supersolution and a subsolution, respectively, in $\{y\ge ct+R\}$ for sufficiently large $R$. {To} apply the comparison principle, we need to compare these with $u(x,y,t)$ on the boundary {$\{y=ct+R\}$} of $\{y\ge ct+R\}$. The parameter $M$ {plays a role in obtaining} the required { inequalities on the boundary}. Theorem~1 is {then} proved by {combining the resulting estimates in $\{y\ge ct+R\}$} and Theorem~B (i).

This paper is organized as follows. In Section 2, we show that $V$ can be approximated by $V_\delta^{\pm}$. In Section 3, we construct supersolutions and subsolutions using $V_\delta^{\pm}$. In Section 4, we establish upper and lower bounds for the solution $u(x,y,t)$ and prove Theorem~1.

\section{Approximation of $V$} \label{app}
In this section, we approximate $V$ by the functions $V_{\delta}^{\pm}$ defined below. This approximation will allow us to prove Theorem~\ref{Main2} by using supersolutions and subsolutions constructed from $V_{\delta}^{\pm}$. These are constructed in Section \ref{Con}. 

 We introduce a moving frame. Write
\begin{equation*}
\label{Mov}
z=y-ct.
\end{equation*}
Then \eqref{Rea-Diff} is transformed into
\begin{equation}\label{MRea-Diff}
\left\{
\begin{aligned}
&u_{t}=\Delta u+cu_{z}+f(u),&& x\in\mathbb{R}^{n-1}, \, z\in\mathbf{R}, \, t>0, \\
&u(x,z,0)=u_{0}(x,z),&&  x\in\mathbb{R}^{n-1}, \, z\in\mathbf{R},
\end{aligned}
\right.
\end{equation} 
where $\Delta=\Delta_x+\partial^2_z=\partial^2_{x_1}+\cdots +\partial^2_{x_{n-1}}+\partial^2_{z}$. In this coordinate, $V$ is transformed into $\tilde{V}=V-ct$ and \eqref{eq5} becomes
\begin{equation}
\left\{
\begin{aligned}\label{eq}
&\tilde{V}_t=\Delta_x \tilde{V}-\lambda_+(c)|\nabla_x\tilde{V}|^2, && x\in\mathbf{R}^{n-1},t>0,\\
&\tilde{V}(x,0)=v_0(x),&&x\in\mathbf{R}^{n-1}.
\end{aligned}
\right.
\end{equation}
For simplicity, in the remainder of the proof, we denote $\tilde{V}$ again by $V$. In addition, $\Gamma(x,t)=\gamma(x,t)-ct$ denotes $\gamma(x,t)$ in this coordinate. $\Gamma(x,t)$ is bounded as shown in \cite{MyPaper}.

\begin{dfn}[$V_{\delta}^{\pm}$]
We define $V_{\delta}^{\pm}$ as a solution of the following equation:
\begin{equation}\label{eq2}
\left\{
\begin{aligned}
&(V_{\delta}^{\pm})_t=\Delta_x V_{\delta}^{\pm}-(\lambda_+(c)\pm \delta)|\nabla_x V_{\delta}^{\pm}|^2, && x\in\mathbf{R}^{n-1}, t>0,\\
&V_{\delta}^{\pm}(x,0)=v_0(x),&& x\in\mathbf{R}^{n-1}.
\end{aligned}
\right.
\end{equation}
\end{dfn}

$V$ is approximated by $V_{\delta}^{\pm}$. More precisely, the following lemma holds.

\begin{lem}\label{lem1_2}
As $\delta\rightarrow0$,
\begin{equation*}
V_{\delta}^{\pm}\rightarrow V \mbox{ in } \mathrm{BC}(\mathbf{R}^{n-1}\times[0,\infty)).
\end{equation*}
\end{lem}

\begin{proof}
First, we transform equation{s} \eqref{eq} and \eqref{eq2} into the heat equation as in \cite{MR2837694}. Let $h_{\delta}^{\pm}(x,t)=\exp(-(\lambda_+(c)\pm\delta)V_{\delta}^{\pm}(x,t)), h(x,t)=\exp(-\lambda_+(c)V(x,t))$. Then,  \eqref{eq} and \eqref{eq2} become
\begin{equation*}
  \left\{
  \begin{aligned}
  &h_{t}=\Delta_{x} h &&x\in\mathbf{R}^{n-1},t>0,\\
  &h(x,0)=\exp(-(\lambda_{+}(c))v_{0}(x)) &&x\in\mathbf{R}^{n-1},
  \end{aligned}
  \right.
  \end{equation*}
  \begin{equation*}
  \left\{
  \begin{aligned}
  &(h_{\delta}^{\pm})_{t}=\Delta_{x} h_{\delta}^{\pm} &&x\in\mathbf{R}^{n-1},t>0,\\
  &h_{\delta}^{\pm}(x,0)=\exp(-(\lambda_{+}(c)\pm\delta)v_{0}(x)) &&x\in\mathbf{R}^{n-1}.
  \end{aligned}
  \right.
  \end{equation*}
Thus,  ${V}_{\delta}^{\pm}(x,t)$ and ${V}(x,t)$ admit the representations
\begin{align*}
   V_{\delta}^{\pm}(x,t)&=-\frac{1}{\lambda_{+}(c)\pm\delta}\log h_{\delta}^{\pm}(x,t)\\
   &=-\frac{1}{\lambda_{+}(c)\pm\delta}\\
   &\quad \times\log\left(\frac{1}{(4\pi t)^{\frac{n-1}{2}}}\int_{\mathbf{R}^{n-1}}\exp\left(-\frac{|x-\eta|^{2}}{4t}\right)\cdot\exp(-(\lambda_{+}(c)\pm\delta)v_{0}(\eta))d\eta\right),\\
   V(x,t)&=-\frac{1}{\lambda_+(c)}\log h(x,t)\\
          &=-\frac{1}{\lambda_{+}(c)}\\
          &\quad\times\log\left(\frac{1}{(4\pi t)^{\frac{n-1}{2}}}\int_{\mathbf{R}^{n-1}}\exp\left(-\frac{|x-\eta|^{2}}{4t}\right)\cdot\exp(-(\lambda_{+}(c))v_{0}(\eta))d\eta\right).
   \end{align*}
Therefore, we have
\begin{align*}
|V_{\delta}^{\pm}-V|\le\left|\frac{\delta}{\lambda_+(c)(\lambda_+(c)\pm\delta)}\log h_{\delta}^{\pm}\right|+\left|\frac{1}{\lambda_+(c)}\log\frac{h_{\delta}^{\pm}}{h}\right|.
\end{align*}
Since $h_{\delta}^{\pm}$ and $h$ are bounded and there exists $c>0$ such that
\begin{equation*}
h(x,t),h_{\delta}^{\pm}(x,t)\ge c,
\end{equation*}
it is sufficient to prove that
\begin{equation}\label{esti}
h_{\delta}^{\pm}\rightarrow h  \mbox{  in  }  \mathrm{BC}(\mathbf{R}^{n-1}\times[0,\infty))\quad(\delta\rightarrow0).
\end{equation}
For $t>0$, 
\begin{align*} 
&|h(x,t)-h_{\delta}^{\pm}(x,t)|\\
&\le\frac{1}{(4\pi t)^{\frac{n-1}{2}}}\int_{\mathbf{R}^{n-1}}\exp\left(-\frac{|x-\eta|^{2}}{4t}\right)\cdot\exp(-\lambda_{+}(c)v_{0}(\eta))|1-\exp(\mp\delta v_0(\eta))|d\eta.
\end{align*}
Since $v_0\in\mathrm{BC}(\mathbf{R}^{n-1})$, \eqref{esti} is proved. At $t=0$, $\lim_{\delta\rightarrow0}\|h(x,0)-h_{\delta}^{\pm}(x,0)\|_{L^\infty}=0$. This completes the proof.
\end{proof}

\section{Construction of supersolutions and subsolutions}\label{Con}
 In this section, we construct supersolutions and subsolutions that play a key role in the proof of Theorem~\ref{Main2}. 
 They are constructed using $V_{\delta}^{\pm}$ and are designed to capture the asymptotic behavior as $z\rightarrow\infty$. 

\begin{lem}\label{lem2_2}
{Suppose that either $c>c^*$ or $c=c^*=2\sqrt{f^{\prime}(0)}$. Let $g\in C^1(\mathbf{R})$ and $\lambda\in[\lambda_-(c),\lambda_+(c)]$ satisfy, for some $\xi_0>0$, 
\begin{gather}
g(u)=f(u)\, (u\in[0,\xi_0]),\\
\lambda^{2}+c\lambda+\sup_{u\in\mathbf{R}}g^{\prime}(u)\le0.
\end{gather}
}
Then, for any $\delta>0$, there exists $R>0$ such that{, for any $M>0$,}
 \begin{equation*}
w^+(x,z,t)=\Phi_{c}(z-V_{\delta}^-(x,t))+ Me^{\lambda z},
\qquad
w^-(x,z,t)=\Phi_{c}(z-V_{\delta}^+(x,t))- Me^{\lambda z}
\end{equation*}
{satisfy}
\begin{align*}
L_{g}[w^+]&=w^+_t-\Delta w^+-cw^+_z-{g}(w^+)\ge0,\\
L_{g}[w^-]&=w^-_t-\Delta w^--cw^-_z-{g}(w^-)\le0,
\end{align*}
{in $\mathbf{R}^{n-1}\times(R,\infty)\times(0,\infty)$}
\end{lem}

\begin{proof}
We only prove that $w^+$ is a supersolution since the proof for $w^-$ is similar. 
{Since \eqref{frac} and $\lim_{z\rightarrow\infty}\Phi_c(z)=0$ hold and $V^-_{\delta}$ is bounded, we can choose $R>0$ such that
\begin{equation*}
\frac{\Phi_c^{\prime\prime}(z-V^-_{\delta}(x,t))}{\Phi_c^{\prime}(z-V^-_{\delta}(x,t))}\ge\lambda_+(c)-\delta,\quad\Phi_c(z-V^-_{\delta}(x,t))\le\xi_0.
\end{equation*}
We remark that $\Phi_c$ satisfies
\begin{equation*}
\Phi_c^{\prime\prime}(z-V^-_{\delta})+c\Phi_c^{\prime}(z-V^-_{\delta})+g(\Phi_c(z-V^-_{\delta}))=0,
\end{equation*}
in $\mathbf{R}^{n-1}\times(R,\infty)\times(0,\infty)$.
Then,}
$\mathrm{L}_{g}[w^+]$ is computed as follows:
\begin{align*}
  \mathrm{L}_{g}[w^{+}]&=(-(V_{\delta}^{-})_{t}+\Delta_{x}V_{\delta}^{-}-\Phi_{c}^{\prime\prime}/\Phi_{c}^{\prime}|\nabla_{x} V_{\delta}^{-}|^{2})\Phi_{c}^{\prime}\\
  &\quad-(\lambda^{2}+c\lambda+\int_{0}^{1}{g}^{\prime}(\Phi_{c}+\tau Me^{\lambda z})d\tau)Me^{\lambda z}\\
  &=(\lambda_{+}(c)-\delta-\Phi_{c}^{\prime\prime}/\Phi_{c}^{\prime})|\nabla_{x} V_{\delta}^{-}|^{2}\Phi_{c}^{\prime}\\
  &\quad-(\lambda^{2}+c\lambda+\int_{0}^{1}{g}^{\prime}(\Phi_{c}+\tau Me^{\lambda z})d\tau)Me^{\lambda z}\\
  &\ge(\lambda_{+}(c)-\delta-\Phi_{c}^{\prime\prime}/\Phi_{c}^{\prime})|\nabla_{x} V_{\delta}^{-}|^{2}\Phi_{c}^{\prime}-(\lambda^{2}+c\lambda+{\sup_{u\in\mathbf{R}}g^{\prime}(u)})Me^{\lambda z}\\
  &{\ge0}.
  \end{align*}
Hence, $\mathrm{L}_{g}[w^+]\ge0$.
\end{proof}

\section{Proof of Theorem \ref{Main2}} \label{prf}
In this section, we prove Theorem \ref{Main2}. To this end, we wish to apply Lemma~2. However, in general, $K=\sup_{u\in\mathbf{R}}f^{\prime}(u)$ may be larger than $f^{\prime}(0)$, and hence the condition required in Lemma~2 need not hold. Thus, we modify the reaction term $f$ away from a neighborhood of 0. This modification is justified using the large-time behavior established in  \cite{MyPaper}. First, we prove the following lemma. In the proof, we use the following property of $\Phi_c(z)$: 
It holds that 
\begin{equation}\label{frac1}
\lim_{z\rightarrow\infty}\frac{\Phi_c(z-a)}{\Phi_c(z)}=e^{-\mu a},
\end{equation}
where $\mu$ is the corresponding decay exponent \eqref{frac}. This is implied from \eqref{frac} as follows
\begin{align*}
\lim_{z\rightarrow\infty}\frac{\Phi_c(z-a)}{\Phi_c(z)}&=\lim_{z\rightarrow\infty}\exp\left(\int_z^{z-a}\frac{\Phi_c^{\prime}(\xi)}{\Phi_c(\xi)}d\xi\right),\\
                                                                  &=e^{-\mu a}.
\end{align*}
This limit is locally uniform in $a\in\mathbf{R}$ by the proof.

\begin{lem}\label{lem4_2}
Both assertions of Theorem \ref{Main2} hold if \eqref{init_asym} is replaced with
\begin{equation}
u_{0}(x,z)=\Phi_{c}(z-v_{0}(x))\quad(z\ge R_1), \label{init5}
\end{equation}
for some $R_1>0$.
\end{lem}

\begin{proof}[Proof of Lemma \ref{lem4_2}] Fix $\varepsilon>0$. We choose appropriate $\delta>0,\lambda\in[\lambda_-(c),\lambda_+(c)],g\in C^1(\mathbf{R})$ to apply Lemma \ref{lem2_2}. First, we choose $\lambda\in(\lambda_-(c),\lambda_+(c))$ when $c>c^*$ and $\lambda=\lambda_-(c)=\lambda_+(c)$ when $c=c^*=2\sqrt{f^{\prime}(0)}$. We remark that, by \eqref{asym} and $\lambda-\lambda_+(c)<0$ for $c>c^*$, 
\begin{align*}
\lim_{z\rightarrow\infty}\frac{e^{\lambda z}}{\Phi_c(z)}&=\lim_{z\to\infty}e^{(\lambda-\lambda_+(c))z+o(z)}\\
                                                                    &=0.
\end{align*}
So, combining this with \eqref{Ccon}, we have
\begin{equation}\label{frac2}
\lim_{z\rightarrow\infty}\frac{e^{\lambda z}}{\Phi_c(z)}=0,
\end{equation}
in both cases.
Moreover, we can choose $\xi_0>0$ such that
\begin{equation}
\lambda^2+c\lambda+\sup_{u\in[0,\xi_0]}f^{\prime}(u)\le0,
\end{equation}
by $\lambda\in(\lambda_-(c),\lambda_+(c))$ for $c>c^*$ and \eqref{CRea} for $c=c^*=2\sqrt{f^{\prime}(0)}$. 
Then,  we choose $\tilde{f}\in C^1(\mathbf{R})$ such that
\begin{gather*}
\tilde{f}(u)=f(u)\,(u\in[0,\xi_0]),\\
\sup_{u\in\mathbf{R}}\tilde{f}^{\prime}(u)\le \sup_{u\in[0,\xi_0]}f^{\prime}(u).
\end{gather*} 
For example, we may choose $\tilde{f}(u)$ as
\begin{equation*}
\tilde{f}(u)=\left\{
\begin{aligned}
&f^{\prime}(\xi_0)(u-\xi_0)+f(\xi_0) && (u>\xi_0),\\
&f(u) && (u\in[0,\xi_0]),\\
&f^{\prime}(0)u && (u<0).
\end{aligned}
\right.
\end{equation*}
By Lemma \ref{lem1_2}, we can choose $\delta>0$ such that 
\begin{equation}
\|V_{\delta}^{\pm}-V\|_{L^{\infty}(\mathbf{R}^{n-1}\times[0,\infty))}<\varepsilon.\label{con1}
\end{equation}
For these $\delta>0, \lambda$ and $g=\tilde{f}$, we can choose $R\ge R_1$ as in Lemma \ref{lem2_2}. The following large-time estimate established in \cite{MyPaper} holds.
\begin{prop}[\cite{MyPaper}]\label{lem3}
Let $u(x,z,t)$ be a solution of \eqref{MRea-Diff}. 
If the initial data $u_{0}$ satisfies \eqref{init1} and \eqref{init3},
then there exist constants $z_{0},z_{1}\in\mathbb{R}$ such that
\begin{equation}
\label{upper}
\limsup_{t\to\infty}\sup_{x\in\mathbb{R}^{n-1}}u(x,z,t)\le\Phi_{c}(z-z_{0})\;\mbox{uniformly in }z\in\mathbb{R},
\end{equation}
\begin{equation}
\label{lower}
\liminf_{t\to\infty}\inf_{x\in\mathbb{R}^{n-1}}u(x,z,t)\ge\Phi_{c}(z-z_{1})\;\mbox{uniformly in }z\in\mathbb{R}.
\end{equation}
The same inequalities hold if \eqref{init2} is assumed instead of \eqref{init3}.
\end{prop}
 From Proposition \ref{lem3}, for sufficiently large $T>0$ and $R>0$, 
\begin{equation*}
u(x,z,t)\le\xi_{0}\,(z\ge R,t\ge T).
\end{equation*}
It remains to obtain an estimate for $u(x,z,t)$ for $t\le T$. $w(z,t)=Ce^{\frac{\lambda_+(c)}{2}(z-at)},C>0$ is a supersolution for sufficiently large $a>0$. By \eqref{init5}, choosing $C>0$ sufficiently large yields $u(x,z,t)\le w(z,t)$.
Therefore, by choosing $R>0$ larger if necessary, we may assume that $R>0$ satisfies
\begin{equation*}
u(x,z,t)\le\xi_{0}\,(z\ge R).\label{con4}
\end{equation*}
Then, $u(x,z,t)$ satisfies 
\begin{equation}\label{eq3}
\left\{
\begin{aligned}
&u_{t}=\Delta u+cu_{z}+\tilde{f}(u),\quad x\in\mathbf{R}^{n-1}, z>R, t>0,\\
&u(x,z,0)=u_{0}(x,z), \hspace{20pt}  x\in\mathbf{R}^{n-1}, z>R.
\end{aligned}
\right.
\end{equation} 
Since $M>0$ in Lemma \ref{lem2_2} is arbitrary, we may choose $M>0$ such that\\
 $M\ge e^{-\lambda R}\max\{\|u_0\|_{L^{\infty}},1\}$. Then, on $\{z=R\}$, we have
\begin{align*}
u(x,R,t)&\le Me^{\lambda R}\\
         &\le w^+(x,R,t).
\end{align*}
Moreover, by \eqref{init5}, 
\begin{equation*}
u(x,z,0)=\Phi_c(z-v_0(x))\le \Phi_c(z-v_0(x))+Me^{\lambda z}=w^+(x,z,0)\quad(z>R).
\end{equation*}
Therefore, applying the comparison principle to \eqref{eq3} on  $\mathbf{R}^{n-1}\times(R,\infty)\times(0,\infty)$, we obtain
\begin{equation*}
u(x,z,t)\le w^+(x,z,t)\quad(z>R).
\end{equation*}
The lower estimate can be established in a similar way. So, we have
\begin{equation*}
w^-(x,z,t)\le u(x,z,t)\le w^+(x,z,t)\quad(z>R).
\end{equation*}
Therefore, by \eqref{con1}, we obtain
\begin{equation*}
\Phi_c(z-V(x,t)+\varepsilon)-Me^{\lambda z}\le u(x,z,t)\le \Phi_c(z-V(x,t)-\varepsilon)+Me^{\lambda z}.
\end{equation*}
Here, by \eqref{frac1} and boundedness of $V(x,t)$, we have
\begin{align*}
\lim_{z\rightarrow\infty} \frac{\Phi_c(z-V(x,t)-\varepsilon)}{\Phi_c(z-V(x,t)-2\varepsilon)}&=\lim_{z\rightarrow\infty} \frac{\Phi_c(z-V(x,t)-\varepsilon)}{\Phi_c(z)}\frac{\Phi_c(z)}{\Phi_c(z-V(x,t)-2\varepsilon)}\\
&=e^{\mu \varepsilon}<1,\\
\lim_{z\rightarrow\infty} \frac{\Phi_c(z-V(x,t)+\varepsilon)}{\Phi_c(z-V(x,t)+2\varepsilon)}&=\lim_{z\rightarrow\infty} \frac{\Phi_c(z-V(x,t)+\varepsilon)}{\Phi_c(z)}\frac{\Phi_c(z)}{\Phi_c(z-V(x,t)+2\varepsilon)}\\
&=e^{-\mu\varepsilon}>1.
\end{align*}
Therefore, combining this with \eqref{frac2}, we can choose $R_2\ge R$ such that 
\begin{equation*}
\Phi_c(z-V(x,t)+2\varepsilon)\le u(x,z,t)\le\Phi_c(z-V(x,t)-2\varepsilon)\quad (z\ge R_2).
\end{equation*}
Then, we have
\begin{align*}
&-\int_0^1\Phi_c^{\prime}(z-\Gamma(x,t)-\tau(V(x,t)-\Gamma(x,t)-2\varepsilon))d\tau(V(x,t)-\Gamma(x,t)-2\varepsilon)\\
&\le u(x,z,t)-\Phi_c(z-\Gamma(x,t))\\
&\le  -\int_0^1\Phi_c^{\prime}(z-\Gamma(x,t)-\tau(V(x,t)-\Gamma(x,t)+2\varepsilon))d\tau(V(x,t)-\Gamma(x,t)+2\varepsilon).
\end{align*}
Here, by boundedness of $\Gamma(x,t)$ and $V(x,t)$, we can choose $M_1>0$ independent of $x,t,\tau$ such that
\begin{equation*}
M_1\le -\Phi_c^{\prime}(R_2-\Gamma(x,t)-\tau(V(x,t)-\Gamma(x,t)\pm2\varepsilon)).
\end{equation*}
Therefore, we obtain
\begin{align*}
V(x,t)-\Gamma(x,t)-2\varepsilon&\le \frac{u(x,R_2,t)-\Phi_c(R_2-\Gamma(x,t))}{-\int_0^1\Phi_c^{\prime}(R_2-\Gamma(x,t)-\tau(V(x,t)-\Gamma(x,t)-2\varepsilon))d\tau}\\
                                          &\le \frac{|u(x,R_2,t)-\Phi_c(R_2-\Gamma(x,t))|}{M_1},\\
\Gamma(x,t)-V(x,t)-2\varepsilon&\le -\frac{u(x,R_2,t)-\Phi_c(R_2-\Gamma(x,t))}{-\int_0^1\Phi_c^{\prime}(R_2-\Gamma(x,t)-\tau(V(x,t)-\Gamma(x,t)+2\varepsilon))d\tau},\\
                                          &\le \frac{|u(x,R_2,t)-\Phi_c(R_2-\Gamma(x,t))|}{M_1}.
\end{align*}
So, by Theorem B (i) with \eqref{init2} in place of \eqref{init3}, we have 
\begin{align*}
&\limsup_{t\rightarrow\infty}\sup_{x\in\mathbf{R}^{n-1}}|\Gamma(x,t)-V(x,t)|\\
&\le \lim_{t\rightarrow\infty}\sup_{x\in\mathbf{R}^{n-1}}\frac{|u(x,R_2,t)-\Phi_c(R_2-\Gamma(x,t))|}{M_1}+2\varepsilon=2\varepsilon.
\end{align*}

Therefore, we conclude that
\begin{equation*}
\limsup_{t\rightarrow\infty}\sup_{x\in\mathbf{R}^{n-1}}|\Gamma(x,t)-V(x,t)|\le2\varepsilon.
\end{equation*}
Since $\varepsilon>0$ is arbitrary, we obtain
\begin{equation*}
\lim_{t\rightarrow\infty}\sup_{x\in\mathbf{R}^{n-1}}|\Gamma(x,t)-V(x,t)|=0.
\end{equation*}
This completes the proof.
\end{proof}
\begin{proof}[Proof of Theorem \ref{Main2}]
First,  for any $\varepsilon>0$, we take $u^+_0, u^-_0\in\mathrm{BC}(\mathbf{R}^n)$ such that 
\begin{equation*}
u^-_0(x,z)\le u_0(x,z) \le u^+_0(x,z) \quad x\in\mathbf{R}^{n-1}, \, z\in\mathbf{R},
\end{equation*}
and, for some $R>0$, 
\begin{equation*}
u_0^{\pm}(x,z)=\Phi_c(z-v_0(x)\mp\varepsilon) \quad x\in\mathbf{R}^{n-1}, \, z>R.
\end{equation*}
Then, we define $u^{\pm}$ as 
\begin{equation*}
\left\{
\begin{aligned}
&u^{\pm}_{t}=\Delta u^{\pm}+cu^{\pm}_{z}+f(u^{\pm}),&& x\in\mathbf{R}^{n-1}, \, z\in\mathbf{R}, \, t>0, \\
&u^{\pm}(x,z,0)=u^{\pm}_{0}(x,z), &&  x\in\mathbf{R}^{n-1}, \, z\in\mathbf{R}.
\end{aligned}
\right.
\end{equation*} 
By the comparison principle, we have 
\begin{equation*}
u^-(x,z,t)\le u(x,z,t)\le u^+(x,z,t) \quad  x\in\mathbf{R}^{n-1}, \, z\in\mathbf{R}, \, t>0.
\end{equation*}
Thus, by Lemma \ref{lem4_2}, we obtain
\begin{equation*}
\limsup_{t\rightarrow\infty}\sup_{x\in\mathbf{R}^{n-1}}|\Gamma(x,t)-V(x,t)|\le\varepsilon.
\end{equation*}
Therefore, since $\varepsilon>0$ is arbitrary, 
\begin{equation*}
\lim_{t\rightarrow\infty}\sup_{x\in\mathbf{R}^{n-1}}|\Gamma(x,t)-V(x,t)|=0.
\end{equation*}
Thus, in the original coordinate, $V(x,t)$ becomes $\tilde{V}(x,t)=V(x,t)+ct$ and $\gamma(x,t)$ becomes $\gamma(x,t)=\Gamma(x,t)+ct$. Therefore, since $\tilde{V}(x,t)-\gamma(x,t)=V(x,t)-\Gamma(x,t)$ Theorem \ref{Main2} is proved.
\end{proof}

\bibliographystyle{abbrv}
\bibliography{English_draft.bib}

@article {MR639447,
    AUTHOR = {Rothe, Franz},
     TITLE = {Convergence to pushed fronts},
   JOURNAL = {Rocky Mountain J. Math.},
  FJOURNAL = {The Rocky Mountain Journal of Mathematics},
    VOLUME = {11},
      YEAR = {1981},
    NUMBER = {4},
     PAGES = {617--633},
      ISSN = {0035-7596,1945-3795},
   MRCLASS = {35K55},
  MRNUMBER = {639447},
       DOI = {10.1216/RMJ-1981-11-4-617},
       URL = {https://doi.org/10.1216/RMJ-1981-11-4-617},
}

@article {MR2837694,
    AUTHOR = {Matano, Hiroshi and Nara, Mitsunori},
     TITLE = {Large time behavior of disturbed planar fronts in the
              {A}llen-{C}ahn equation},
   JOURNAL = {J. Differential Equations},
  FJOURNAL = {Journal of Differential Equations},
    VOLUME = {251},
      YEAR = {2011},
    NUMBER = {12},
     PAGES = {3522--3557},
      ISSN = {0022-0396,1090-2732},
   MRCLASS = {37L15 (35B35 35B40 35K58 35K93 37H99)},
  MRNUMBER = {2837694},
MRREVIEWER = {Patricia\ Nunes\ da Silva},
       DOI = {10.1016/j.jde.2011.08.029},
       URL = {https://doi.org/10.1016/j.jde.2011.08.029},
}

@article {MR494541,
    AUTHOR = {Bramson, Maury D.},
     TITLE = {Maximal displacement of branching {B}rownian motion},
   JOURNAL = {Comm. Pure Appl. Math.},
  FJOURNAL = {Communications on Pure and Applied Mathematics},
    VOLUME = {31},
      YEAR = {1978},
    NUMBER = {5},
     PAGES = {531--581},
      ISSN = {0010-3640,1097-0312},
   MRCLASS = {60J80},
  MRNUMBER = {494541},
MRREVIEWER = {S\o ren\ Asmussen},
       DOI = {10.1002/cpa.3160310502},
       URL = {https://doi.org/10.1002/cpa.3160310502},
}

@article {MR705746,
    AUTHOR = {Bramson, Maury},
     TITLE = {Convergence of solutions of the {K}olmogorov equation to
              travelling waves},
   JOURNAL = {Mem. Amer. Math. Soc.},
  FJOURNAL = {Memoirs of the American Mathematical Society},
    VOLUME = {44},
      YEAR = {1983},
    NUMBER = {285},
     PAGES = {iv+190},
      ISSN = {0065-9266,1947-6221},
   MRCLASS = {60J65 (35K55 92A10)},
  MRNUMBER = {705746},
MRREVIEWER = {Kazuaki\ Taira},
       DOI = {10.1090/memo/0285},
       URL = {https://doi.org/10.1090/memo/0285},
}

@article {KPP,
    AUTHOR = {Kolmogorov, A.N. and Petrovskii, I.G. and Piskunov, N.S.},
     TITLE = {\'{E}tude de l'\'{e}quation de la diffusion avec croissance de la quantit\'{e} de mati\`{e}re et son application \'{a} un probl\`{e}me biologique},
   JOURNAL = {Bull. Univ. Etat Moscou, Ser. Inter. A 1},
      YEAR = {1937},
     PAGES = {1-26}
}

@article {MR509494,
    AUTHOR = {Uchiyama, K\Bohei},
     TITLE = {The behavior of solutions of some nonlinear diffusion
              equations for large time},
   JOURNAL = {J. Math. Kyoto Univ.},
  FJOURNAL = {Journal of Mathematics of Kyoto University},
    VOLUME = {18},
      YEAR = {1978},
    NUMBER = {3},
     PAGES = {453--508},
      ISSN = {0023-608X},
   MRCLASS = {35B40 (35K55)},
  MRNUMBER = {509494},
MRREVIEWER = {M.\ H.\ Protter},
       DOI = {10.1215/kjm/1250522506},
       URL = {https://doi.org/10.1215/kjm/1250522506},
}

@article {MR422875,
    AUTHOR = {Kametaka, Yoshinori},
     TITLE = {On the nonlinear diffusion equation of
              {K}olmogorov-{P}etrovskii-{P}iskunov type},
   JOURNAL = {Osaka Math. J.},
  FJOURNAL = {Osaka Mathematical Journal},
    VOLUME = {13},
      YEAR = {1976},
    NUMBER = {1},
     PAGES = {11--66},
      ISSN = {0388-0699},
   MRCLASS = {35K55 (35Q99)},
  MRNUMBER = {422875},
MRREVIEWER = {Alan\ Jeffrey},
       URL = {http://projecteuclid.org/euclid.ojm/1200758320},
}

@article {MR803086,
    AUTHOR = {Lau, Ka-Sing},
     TITLE = {On the nonlinear diffusion equation of {K}olmogorov,
              {P}etrovsky, and {P}iscounov},
   JOURNAL = {J. Differential Equations},
  FJOURNAL = {Journal of Differential Equations},
    VOLUME = {59},
      YEAR = {1985},
    NUMBER = {1},
     PAGES = {44--70},
      ISSN = {0022-0396,1090-2732},
   MRCLASS = {35B40 (35K55 92A15)},
  MRNUMBER = {803086},
MRREVIEWER = {Maury\ D.\ Bramson},
       DOI = {10.1016/0022-0396(85)90137-8},
       URL = {https://doi.org/10.1016/0022-0396(85)90137-8},
}

@article {MR3746497,
    AUTHOR = {Wang, Xiaohuan},
     TITLE = {Planar traveling waves of mono-stable reaction-diffusion
              equations},
   JOURNAL = {Z. Anal. Anwend.},
  FJOURNAL = {Zeitschrift f\"ur Analysis und ihre Anwendungen. Journal of
              Analysis and its Applications},
    VOLUME = {37},
      YEAR = {2018},
    NUMBER = {1},
     PAGES = {51--72},
      ISSN = {0232-2064,1661-4534},
   MRCLASS = {35K57 (35B35 35C07 35K15 35K91)},
  MRNUMBER = {3746497},
       DOI = {10.4171/ZAA/1602},
       URL = {https://doi.org/10.4171/ZAA/1602},
}

@article {MR4412555,
    AUTHOR = {Giletti, Thomas},
     TITLE = {Monostable pulled fronts and logarithmic drifts},
   JOURNAL = {NoDEA Nonlinear Differential Equations Appl.},
  FJOURNAL = {NoDEA. Nonlinear Differential Equations and Applications},
    VOLUME = {29},
      YEAR = {2022},
    NUMBER = {4},
     PAGES = {Paper No. 35, 42},
      ISSN = {1021-9722,1420-9004},
   MRCLASS = {35K57},
  MRNUMBER = {4412555},
MRREVIEWER = {Katharina\ Hopf},
       DOI = {10.1007/s00030-022-00766-3},
       URL = {https://doi.org/10.1007/s00030-022-00766-3},
}

@article {MR682241,
    AUTHOR = {Stokes, A. N.},
     TITLE = {On two types of moving front in quasilinear diffusion},
   JOURNAL = {Math. Biosci.},
  FJOURNAL = {Mathematical Biosciences},
    VOLUME = {31},
      YEAR = {1976},
    NUMBER = {3-4},
     PAGES = {307--315},
      ISSN = {0025-5564,1879-3134},
   MRCLASS = {92A10 (35K10)},
  MRNUMBER = {682241},
       DOI = {10.1016/0025-5564(76)90087-0},
       URL = {https://doi.org/10.1016/0025-5564(76)90087-0},
}

@article{MyPaper,
    AUTHOR  = {Kiyono, Ryo},
    TITLE   = {Convergence to pushed fronts and the behavior of level sets in monostable reaction-diffusion equations},
    NOTE    = {arXiv:2602.09806},
}

\end{document}